\documentclass[11pt,reqno]{amsart}
\usepackage{amsmath,amssymb,microtype}
\usepackage[hidelinks]{hyperref}
\allowdisplaybreaks[2]
\numberwithin{equation}{section}
\newtheorem{theorem}{Theorem}[section]
\newtheorem{lemma}[theorem]{Lemma}
\newtheorem{proposition}[theorem]{Proposition}
\newtheorem{corollary}[theorem]{Corollary}
\theoremstyle{definition}

\theoremstyle{remark}
\newtheorem{remark}[theorem]{Remark}
\newtheorem*{theoremA}{Theorem A}
\newtheorem*{theoremB}{Theorem B}
\newcommand{\R}{\mathbb R}
\newcommand{\C}{\mathbb C}
\newcommand{\Z}{\mathbb Z}
\newcommand{\Sph}{\mathbb S}

\newcommand{\vol}{\operatorname{vol}}
\newcommand{\dd}{\,d}

\title[Harmonic representatives on round spheres]{Harmonic representatives of prescribed degree on round spheres}
\author{Hai Zhang}
\hypersetup{pdftitle={Harmonic representatives of prescribed degree on round spheres},
  pdfauthor={Hai Zhang},pdfsubject={Harmonic maps and prescribed Brouwer degree}}
\subjclass[2020]{Primary 58E20. Secondary 35J60, 58E05.}
\keywords{Harmonic maps, Brouwer degree, round spheres, equivariant min--max, Morse index.}

\begin{document}

\begin{abstract}
J. Eells and S. T. Yau raised the question on the existence of harmonic representatives of $\pi_n(\Sph^n)$, see \cite{EL83,Y82}. We construct smooth harmonic self-maps of unit round spheres in every degree.  For dimensions at least four, we use profiles for the splitting $\Sph^n=\Sph^0*\Sph^1*\Sph^{n-3}$. The radial extension of a degree-$d$ rational map on the normal two-sphere gives a singular reference map. We minimize a penalized energy in the real and complex components and use even min--max in the remaining component. Close to the reference energy, the first two components persist. A bound on the profile Morse index excludes the nonconstant tangent map at the remaining singular orbit. For each nonzero degree $d$, the construction gives smooth representatives with Dirichlet energies approaching $2|d|(n-1)\vol(\Sph^n)$ from below.
\end{abstract}

\maketitle

\section{Introduction}

Let $\Sph^n$ carry its unit round metric. The homotopy class of a self-map is determined by its Brouwer degree. We ask whether each class contains a smooth critical point of the Dirichlet energy. For a sphere-valued map $U$ we write
\begin{equation}
 D(U)=\int_{\Sph^n}|dU|^2,\qquad
 \tau(U)=\Delta U+|dU|^2U,\qquad
 \Delta=\operatorname{div}\nabla .
 \label{eq:energy}
\end{equation}
The harmonic map equation is $\tau(U)=0$.

Smith's harmonic joins represent every degree in dimensions one through seven \cite{SmithThesis,Smith}. Further constructions from joins and equivariance are developed in \cite{ER,Gastel,PS}. They reduce the equation by prescribing angular data. A difficulty in the variational construction is that the class of finite-energy profiles admits maps whose angular data collapse along a positive-dimensional orbit. The energy on a nonzero degree class also has infimum zero for $n>2$, as is seen by localizing a representative in a small ball.

\begin{theoremA}[Prescribed degree]
For every $n\geq 1$ and $d\in\Z$ there exists a smooth harmonic map $U:\Sph^n\to\Sph^n$ of degree $d$.
\end{theoremA}

\begin{theoremB}[Accumulation of energies]
Suppose $n\geq4$ and $d\ne0$. There is a sequence of smooth harmonic self-maps $U_j$ of $\Sph^n$, of degree $d$, with
\[
 D(U_j)<2|d|(n-1)\vol(\Sph^n),\qquad
 D(U_j)\longrightarrow 2|d|(n-1)\vol(\Sph^n).
\]
In particular, there are infinitely many distinct representatives in that degree.
\end{theoremB}

Put $m=n-3$ and realize $\Sph^n$ as the unit sphere in $\R\oplus\C\oplus\R^{m+1}$. We use the angular form
\[
 U(s,z,X)=\big(a(s,r),\,b(s,r)e^{id\theta},\,c(s,r)Y\big),
 \qquad z=re^{i\theta},\quad X=qY.
\]
Here $a$ is odd in $s$ and $b,c$ are even. The critical points will satisfy $sa>0$ for $s\ne0$ and $b>0$ for $r>0$. The sign of $c$ can vary. The orbit $\Sigma=\{s=z=0\}$ has normal dimension three for every $m$. The reference map is the radial extension of the degree-$d$ rational map on the normal $\Sph^2$. It minimizes among profiles with $c=0$ and has infinite profile Morse index in the full class. The strict Hardy comparison is $2d>1/4$ for $d\geq1$.

Section~\ref{sec:profiles} derives the profile equation and the two properties of the reference map. Section~\ref{sec:minmax} constructs penalized critical points of bounded profile index. Section~\ref{sec:rigidity} identifies limits near the reference energy. Section~\ref{sec:limit} passes to weakly harmonic maps. Section~\ref{sec:tangent} classifies the tangent profiles and proves smoothness. Section~\ref{sec:degree} computes the degree and completes the proofs.

\section{The profile equation and the singular reference map}\label{sec:profiles}

Throughout Sections~\ref{sec:profiles}--\ref{sec:degree} we fix $m\geq1$ and $d\geq1$. Write $r=|z|$, $q=|X|$ and $R=(s^2+r^2)^{1/2}$. The profile space consists of maps of the angular form in the introduction with the stated parity. Equivalently, it is the fixed space for the equivariance conditions given by
\[
\begin{aligned}
 (s,z,X)&\mapsto(-s,z,X), & (a,B,C)&\mapsto(-a,B,C),\\
 (s,z,X)&\mapsto(s,e^{it}z,X), & (a,B,C)&\mapsto(a,e^{idt}B,C),\\
 (s,z,X)&\mapsto(s,\bar z,X), & (a,B,C)&\mapsto(a,\bar B,C),\\
 (s,z,X)&\mapsto(s,z,LX), & (a,B,C)&\mapsto(a,B,LC)
 \quad (L\in O(m+1)).
\end{aligned}
\]
The space of equivariant ambient fields in $H^1\cap L^4$ is closed. Smooth equivariant fields are dense by smoothing and averaging over this group. For an invariant functional, a critical point in the fixed space is a full critical point. Indeed, its first variation takes the same value on a test field and on its group average.

On the regular set the following formula holds, with scalar gradients on the source sphere,
\begin{equation}
 e=|dU|^2=|\nabla a|^2+|\nabla b|^2+|\nabla c|^2+
 \frac{d^2b^2}{r^2}+\frac{mc^2}{q^2}.
 \label{eq:density}
\end{equation}
The angular form of the Laplacian gives the full harmonic equation as
\begin{equation}
 -\Delta a=ea,\qquad
 -\Delta b+\frac{d^2}{r^2}b=eb,\qquad
 -\Delta c+\frac{m}{q^2}c=ec .
 \label{eq:profile}
\end{equation}
We use the index of the second variation restricted to smooth equivariant tangent fields. For $D/2$ its quadratic form is $\int(|dZ|^2-e|Z|^2)$.

Let $v_d:\Sph^2\to\Sph^2$ be the rational map induced by $\zeta\mapsto\zeta^d$ in stereographic coordinates. In the angular coordinates with $s/R=\cos\varphi$, set $x=\log\tan(\varphi/2)$. Then
\begin{equation}
 v_d=(A,B e^{id\theta}),\qquad A=-\tanh(dx),\qquad B=\operatorname{sech}(dx).
 \label{eq:rational}
\end{equation}
It has $D(v_d)=8\pi d$, since it is conformal and of degree $d$. Set
\begin{equation}
 \begin{aligned}
 V(s,z,X)&=\big(v_d(s/R,z/R),0\big),&
 e_*&=\frac{|dv_d|^2}{R^2},\\
 D_*&=D(V)=2d(n-1)\vol(\Sph^n).
 \end{aligned}
 \label{eq:V}
\end{equation}
Indeed, $R^2$ has beta distribution with parameters $3/2$ and $(m+1)/2$, so that the average of $R^{-2}$ over $\Sph^n$ is $m+2=n-1$. The map $V$ is weakly harmonic. It solves the equation on $R>0$, and the cutoff error across $\Sigma$ tends to zero because a cutoff on a tube of radius $\delta$ has squared gradient integral $O(\delta)$.

\begin{lemma}[The zero last component]\label{lem:slice}
Every sphere-valued $H^1$ profile with $c=0$ has energy at least $D_*$.
\end{lemma}
\begin{proof}
On almost every normal slice $\Sph^2$, write the components as $A_0(\varphi)$ and $B_0(\varphi)e^{id\theta}$. The trace at the equator has $A_0(\pi/2)=0$. The integrability of $B_0^2/\sin\varphi$ gives sequences at both poles along which $B_0\to0$ and $|A_0|\to1$. On compact subintervals the profile is absolutely continuous. The derivative of $A_0^2+B_0^2=1$ gives $|A_0'|\leq |B_0|(A_0'^2+B_0'^2)^{1/2}$. Thus
\[
 \sin\varphi(A_0'^2+B_0'^2)+\frac{d^2B_0^2}{\sin\varphi}
 \geq 2d|A_0'|.
\]
Integration on both hemispheres gives a slice energy at least $8\pi d$. In the metric written in $(R,\varphi,\theta,Y)$, the slice density carries the factor $R^{-2}$, and the $R$-derivative contributes nonnegative energy. Integrating gives the result.
\end{proof}

\begin{lemma}[Negative normal variations]\label{lem:hardy}
For every $k\geq1$ there is a $k$-dimensional space $E_k$ of smooth last-component fields $C=cY$, supported away from $\Sigma$ and $q=0$, on which
\[
 Q_*(C)=\int_{\Sph^n}(|dC|^2-e_*|C|^2)
\]
is negative definite.
\end{lemma}
\begin{proof}
Take $C=\eta(R)Y$. Up to the angular volumes its quadratic form is
\[
 \int_0^1 R^2(1-R^2)^{(m-1)/2}
 \left((1-R^2)\eta'^2+\frac{m}{1-R^2}\eta^2-\frac{2d}{R^2}\eta^2\right)\dd R .
\]
The substitution $\eta(R)=R^{-1/2}\chi(\log R)$ gives
\[
 \int_0^\infty(R^2\eta'^2-2d\eta^2)\dd R
 =\int_{\R}\left(\chi'^2-(2d-\tfrac14)\chi^2\right).
\]
Stretch the support of $\chi$ to make the last integral negative. Translating the stretched support towards $-\infty$ preserves this value and makes the spherical correction tend to zero. Take $k$ disjoint supports in this way.
\end{proof}

\section{Penalized critical points}\label{sec:minmax}

Write $U=(P,C)$ for the first two and the last target blocks. Put $F=(s,z^d,0)$ and, for $\epsilon>0$, define on equivariant $H^1\cap L^4$
\begin{equation}
 J_\epsilon(U)=\int_{\Sph^n}
 \left(|dU|^2+\frac{(1-|U|^2)^2}{2\epsilon^2}-2\epsilon F\cdot U\right).
 \label{eq:penalized}
\end{equation}
It is invariant under $(P,C)\mapsto(P,-C)$. In this section all limits in dimension of the Galerkin spaces are taken at fixed $\epsilon$.

\begin{lemma}[Partial minimization]\label{lem:partial}
For each fixed smooth equivariant $C$, minimization in $P$ gives a unique smooth $P_\epsilon(C)$. Its scalar components satisfy $sa>0$ for $s\ne0$ and $b>0$ for $r>0$. The dependence on $C$ is smooth on any finite-dimensional space of smooth last-component fields.
\end{lemma}
\begin{proof}
The quartic and gradient terms bound a minimizing sequence in $H^1\cap L^4$. Rellich compactness provides almost-everywhere convergence, and lower semicontinuity gives the minimum. Folding the amplitudes to $\operatorname{sgn}(s)|a|$ and $|b|$ preserves the first two terms and decreases the forcing term. The odd trace at $s=0$ makes the first folding admissible. A minimizer is bounded, as follows by truncation of $P$ to a sufficiently large ball centered at zero. On the region $|P|$ exceeds the truncation radius, the potential minus the forcing is increasing on each ray. The weak Euler equation and elliptic bootstrapping then give smoothness. For $p=(1-|P|^2-|C|^2)/\epsilon^2$ the amplitude equations are
\begin{equation}
 -\Delta a=pa+\epsilon s,\qquad
 -\Delta b+\frac{d^2}{r^2}b=pb+\epsilon r^d .
 \label{eq:forcedP}
\end{equation}
The maximum principle on the positivity regions gives the strict signs.

Define $Q_p(H)=\int(|dH|^2-p|H|^2)$ for first-block fields $H=(h_1,h_2e^{id\theta},0)$. Testing the positive scalar equations on $s>0$ and $r>0$ against the square of an amplitude divided by the corresponding positive solution gives
\begin{equation}
 Q_p(H)\geq\epsilon\int_{\Sph^n}\left(\frac{|s|}{|a|}h_1^2+\frac{r^d}{b}h_2^2\right)>0
 \quad (H\ne0).
 \label{eq:ground}
\end{equation}
The discarded terms are integrals of the positive solutions squared times the squared gradients of the quotients. The odd amplitude has zero trace at the equator, so the first test extends by the $H^1_0$ density theorem on the hemisphere. A cutoff at $r=0$ for the second test costs at most a constant times the integral of $h_2^2/r^2$ in the cutoff tube. This tends to zero by \eqref{eq:density}. Fatou's lemma gives \eqref{eq:ground} for all fields in the form domain.

Using the Euler equation, for $H=\widetilde P-P$ one obtains
\begin{equation}
 J_\epsilon(\widetilde P,C)-J_\epsilon(P,C)
 =Q_p(H)+\frac{1}{2\epsilon^2}\int (|\widetilde P|^2-|P|^2)^2.
 \label{eq:diff}
\end{equation}
Thus the folded minimizer is unique. Its Hessian in $P$, divided by two, is $Q_p(H)+2\epsilon^{-2}\int(P\cdot H)^2$. This elliptic form has a positive $L^2$ spectral gap. Otherwise an $L^2$-normalized minimizing sequence with form tending to zero would be bounded in $H^1$ and converge strongly in $L^2$ to a nonzero null vector, contradicting \eqref{eq:ground}. The same bound and boundedness of the lower-order coefficients give coercivity on $H^1$. The associated operator is invertible on the equivariant Schauder spaces by elliptic regularity. The implicit function theorem gives smooth local dependence. For any nearby parameter the resulting branch agrees with the minimum. To see this, minima converge in $H^1$ by uniqueness and the minimizing property, and in $C^{2,\alpha}$ by the uniform truncation bound and the Euler equation. This identifies the local branch with $P_\epsilon(C)$.
\end{proof}

Set $\mathcal F_\epsilon(C)=J_\epsilon(P_\epsilon(C),C)$. Fix increasing finite-dimensional spaces $\mathcal C_N$ of smooth equivariant last-component fields with dense union in $H^1\cap L^4$, containing each fixed $E_k$ for all sufficiently large $N$. Let
\begin{equation}
 L_{\epsilon,N,k}=\inf_{\gamma\ {\rm odd}}\ \max_{\xi\in\Sph^{k-1}}
      \mathcal F_\epsilon(\gamma(\xi)),\qquad
 \gamma:\Sph^{k-1}\longrightarrow\mathcal C_N\quad\text{continuous}.
 \label{eq:minmax}
\end{equation}

\begin{lemma}[The upper comparison]\label{lem:upper}
For each $k$ there is $\gamma_k>0$ such that, for all sufficiently large $N$,
\[
 L_{\epsilon,N,k}\leq D_*-\gamma_k.
\]
Moreover, $\mathcal F_\epsilon(0)\to D_*$ as $\epsilon\downarrow0$.
\end{lemma}
\begin{proof}
Use $U_C=(\sqrt{1-|C|^2}\,V,C)$ for $C$ near zero in $E_k$, writing $V$ in its first two blocks. This has unit norm and $F\cdot U_C\geq0$. Its energy is
\[
 D(U_C)=D_*+Q_*(C)+\int\frac{c^2|\nabla c|^2}{1-c^2}.
\]
The last term is quartic on $E_k$ near zero. A sufficiently small sphere in $E_k$ gives the stated strict upper bound. For $C=0$, the competitor $V$ gives $\mathcal F_\epsilon(0)\leq D_*$. The minima have bounded $H^1$ norm and the penalty forces any $L^2$ limit to be sphere-valued. The last component is zero. Lemma~\ref{lem:slice}, lower semicontinuity and the vanishing forcing term give the reverse inequality in the limit.
\end{proof}

\begin{proposition}[Critical points and their index]\label{prop:minmax}
Fix $k$ and take $\epsilon$ sufficiently small. There is a smooth equivariant $U_{\epsilon,k}$ satisfying
\begin{equation}
 -\Delta U_{\epsilon,k}=p_{\epsilon,k}U_{\epsilon,k}+\epsilon F,\qquad
 p_{\epsilon,k}=\frac{1-|U_{\epsilon,k}|^2}{\epsilon^2}.
 \label{eq:euler}
\end{equation}
Its first two amplitudes have the signs of Lemma~\ref{lem:partial}. Its profile index for $J_\epsilon$ is at most $k-1$, and its energy is $L_{\epsilon,k}=\lim_{N\to\infty}L_{\epsilon,N,k}$.
\end{proposition}
\begin{proof}
On $\mathcal C_N$ the reduced functional is smooth, even and proper on sublevels by the quartic term of \eqref{eq:penalized}. Lemma~\ref{lem:upper} shows that its min--max value is strictly below its value at zero. Here the finite-dimensional deformation and index argument takes place in the free quotient $(\mathcal C_N\setminus\{0\})/\{\pm1\}$. In detail, one may take smooth Morse perturbations supported in a compact band about the level and lift them to even perturbations of the reduced functional. If every critical point at the resulting level has index at least $k$, the stable disks of the descending flow have codimension at least $k$. A map with parameter space $\mathbb{RP}^{k-1}$ can be perturbed off these disks and deformed below the level. The perturbation is a homotopy and lifts to an odd homotopy of the original sweepout by the covering homotopy property. This contradicts the defining infimum. The argument uses a band with regular endpoints and no other critical values near the level for the Morse perturbation. Compactness of the band and convergence of the perturbations in $C^2$ give an unperturbed critical point with index at most $k-1$. This is the finite-dimensional deformation argument for the upper Morse index bound \cite{Michelat}.

At such a critical point $U_N=(P_\epsilon(C_N),C_N)$, the full Hessian on all first-component fields and last-component fields in $\mathcal C_N$ has the same index as the reduced Hessian. Indeed, the linear splitting
\[
 (H,K)=(H-DP_\epsilon(C_N)[K],0)+(DP_\epsilon(C_N)[K],K)
\]
is orthogonal for the Hessian, by differentiation of the first-component stationarity condition. The first summand is positive by Lemma~\ref{lem:partial}.

At fixed $\epsilon$ the energy bound controls $U_N$ in $H^1\cap L^4$. Along a subsequence $U_N$ converges weakly in both spaces, strongly in $L^2$ and almost everywhere. The cubic term converges weakly in $L^{4/3}$ by boundedness and almost-everywhere convergence. Testing on the dense union of the Galerkin spaces and all first-component fields gives \eqref{eq:euler} for the limit. Averaging gives the equation for arbitrary ambient tests. Testing both equations with their own maps gives
\[
 \int |dU|^2+\epsilon^{-2}\int |U|^4
  =\epsilon^{-2}\int |U|^2+\epsilon\int F\cdot U
\]
for $U_N$ and for the limit. Convergence of the right side and weak lower semicontinuity imply strong $H^1\cap L^4$ convergence. The levels are decreasing in $N$ and bounded below, which proves the energy statement. Strong convergence and density preserve the upper index bound. More explicitly, any finite-dimensional negative space for the limit can be approximated by fields in the Galerkin spaces, and the quartic Hessian converges on these fields by strong $L^4$ convergence.

For the weak solution of \eqref{eq:euler}, test with $(1-K/|U|)_+U$, taking $K>1$ so that $(K^2-1)K>\epsilon^3\|F\|_\infty$. The gradient term is nonnegative, while the right side is negative on $|U|>K$. This gives $|U|\leq K$, and in particular $|U|\leq1+O(\epsilon^3)$ for small $\epsilon$. Elliptic bootstrapping gives smoothness. The sign conditions persist by almost-everywhere convergence and then become strict by \eqref{eq:forcedP}. Formula \eqref{eq:ground} applies to the limit as well.
\end{proof}

\section{The comparison level and persistence of the first two components}\label{sec:rigidity}

\begin{lemma}[Lower comparison for large parameter spaces]\label{lem:lower}
For each $\delta>0$ there are $k_0$ and $\epsilon_0>0$ such that
\[
 L_{\epsilon,N,k}\geq D_*-\delta
\]
for $k\geq k_0$, $0<\epsilon<\epsilon_0$ and $N$ sufficiently large to admit the comparison in Lemma~\ref{lem:upper}.
\end{lemma}
\begin{proof}
If the conclusion fails, choose $k_j\to\infty$, $\epsilon_j\downarrow0$ and odd sweepouts with energies bounded above by $D_*-\delta/2$. Let $\{\psi_i\}$ be a complete orthonormal family in the equivariant last-block $L^2$ space. Borsuk--Ulam applied to the first $k_j-1$ projections gives a field $C_j$ in the sweepout with $\langle C_j,\psi_i\rangle=0$ for $i<k_j$. For $U_j=(P_{\epsilon_j}(C_j),C_j)$ the energy bound gives uniform $H^1\cap L^4$ control, by the quartic penalty and Young's inequality for the forcing. It also gives $\int(1-|U_j|^2)^2=O(\epsilon_j^2)$. Along a subsequence $C_j\to0$ in $L^2$ by compactness and the projection conditions. The limiting map therefore has $C=0$ and unit norm. Its energy is at most $D_*-\delta/2$, contrary to Lemma~\ref{lem:slice}.
\end{proof}

\begin{lemma}[Rigidity at the reference level]\label{lem:rigid}
Let $\epsilon_j\downarrow0$. Suppose $U_j$ are smooth equivariant solutions of \eqref{eq:euler}, with $sa_j>0$ for $s\ne0$ and $b_j>0$ for $r>0$. If $J_{\epsilon_j}(U_j)\to D_*$, then $U_j\to V$ strongly in $L^2$.
\end{lemma}
\begin{proof}
Put $p_j=(1-|U_j|^2)/\epsilon_j^2$. The truncation argument of Proposition~\ref{prop:minmax} gives $|U_j|\leq1+O(\epsilon_j^3)$ and $p_j\geq-O(\epsilon_j)$. Testing the equation with $U_j$ gives the identity
\begin{equation}
 D_*-J_{\epsilon_j}(U_j)
  =Q_{p_j}(V)+\frac{\epsilon_j^2}{2}\int p_j^2+\epsilon_j\int F\cdot U_j .
 \label{eq:gap}
\end{equation}
All three terms on the right are nonnegative by \eqref{eq:ground} and the signs. In particular, $Q_{p_j}(V)\to0$. Here $V$ belongs to the first-component form domain and $Q_{p_j}(V)=D_*-\int p_j$.

Since $Q_{p_j}$ is nonnegative, its polarized form satisfies Cauchy--Schwarz. For bounded invariant $h\in H^1$ we have
\[
 Q_{p_j}(V,hV)=\int (e_*-p_j)h,\qquad
 Q_{p_j}(hV)\leq\int\big(|dh|^2+(e_*+O(\epsilon_j))h^2\big).
\]
These identities use $|V|=1$ almost everywhere. Take $h=U_j\cdot\Phi$ for a smooth equivariant test $\Phi$. The last bound is uniform, so the Euler equation implies
\[
 -\Delta U_\infty=e_*U_\infty
\]
for any weak $H^1$ and strong $L^2$ limit $U_\infty$. In passing on the right against $e_*$, use almost-everywhere convergence, boundedness and $e_*\in L^1$. Equivariant averaging gives the full equation. Also $|U_\infty|=1$ almost everywhere by the penalty.

The limit is smooth on $R>0$ by the linear equation. The functions $A,B$ in \eqref{eq:rational}, lifted radially, solve their respective equations with potential $e_*$. Testing by the corresponding amplitudes of $U_\infty$ shows that these amplitudes belong to the kernels of the scalar forms. To justify this, first cut off at $R=0$ and then remove that cutoff, using boundedness, $e_*\leq C/R^2$ and the $O(\delta)$ cutoff cost in normal dimension three. The first amplitude has zero trace at the equator. The angular term in \eqref{eq:density} justifies the cutoff at $r=0$ for the second amplitude. The ground-state identity consequently gives
\[
 a_\infty=\alpha A,\qquad b_\infty=\beta B,\qquad \alpha,\beta\geq0.
\]
For example, the form of a cutoff of $a_\infty$ controls the integral of $A^2|\nabla(a_\infty/A)|^2$ on every compact subset of $s>0$. The limiting form is zero. Connectedness and oddness give the assertion on both hemispheres, and the argument for $b_\infty$ is the same on $r>0$.

It follows from the sphere constraint that $c_\infty^2=1-\alpha^2 A^2-\beta^2 B^2$, a function of the normal direction alone. At $q=0$ the last target block vanishes by smoothness and $O(m+1)$ equivariance. Every normal direction occurs at $q=0$, so this expression vanishes identically. Evaluating at a pole and on the equator of the normal sphere gives $\alpha=\beta=1$. Hence $U_\infty=V$, which identifies every subsequential limit.
\end{proof}

\begin{corollary}\label{cor:persistence}
There exist $\delta_0,\kappa,\epsilon_0>0$ such that every solution as in Lemma~\ref{lem:rigid} with $J_\epsilon(U)\geq D_*-\delta_0$ and $0<\epsilon<\epsilon_0$ satisfies
\[
 \int a^2\geq\kappa,\qquad \int b^2\geq\kappa.
\]
Given any $0<\delta<\delta_0$, one can choose a fixed $k$ so that for all sufficiently small $\epsilon$ the critical points of Proposition~\ref{prop:minmax} satisfy
\begin{equation}
 D_*-\delta\leq J_\epsilon(U_{\epsilon,k})\leq D_*-\gamma_k .
 \label{eq:band}
\end{equation}
\end{corollary}

\begin{proof}
Identity \eqref{eq:gap} bounds all the levels in question above by $D_*$. If the first assertion failed along shrinking thresholds, Lemma~\ref{lem:rigid} would force convergence in $L^2$ to $V$, whose two amplitudes have positive squared integrals. The second assertion follows from Lemmas~\ref{lem:lower} and \ref{lem:upper}. The index bound is $k-1$ with this same $k$ throughout the limit $\epsilon\downarrow0$.
\end{proof}

\section{The limit of the penalized critical points}\label{sec:limit}

Fix $k$ as in Corollary~\ref{cor:persistence}. Let $U_j=U_{\epsilon_j,k}$ for $\epsilon_j\downarrow0$ and take a subsequence convergent weakly in $H^1$, strongly in $L^2$ and almost everywhere. Denote its limit by $U$. We have $|U|=1$, and the first two amplitudes survive by Corollary~\ref{cor:persistence}.

\begin{lemma}[Local convergence and index]\label{lem:local}
The limit is weakly harmonic on $\Sph^n$ and smooth on $\Sph^n\setminus\Sigma$. The convergence is strong in $H^1_{\rm loc}$ on this complement. There $sa>0$ for $s\ne0$ and $b>0$ for $r>0$. The profile index on $\Sph^n\setminus\Sigma$ is at most $k-1$.
\end{lemma}

\begin{proof}
Since $p_j\geq-O(\epsilon_j)$, \eqref{eq:forcedP} gives the scalar supersolution inequalities on $s>0$ and $r>0$, with potentials bounded on compact subsets. Weak Harnack and the nontrivial $L^2$ limits give positive lower bounds on compact subsets of these regions. One first obtains a lower bound in a ball with a nonzero limit, and propagates it by a chain of overlapping balls. On $s<0$ use oddness. Consequently every point outside $\Sigma$ has a neighborhood on which $h_j=U_j\cdot\nu\geq\eta>0$ for some fixed unit vector $\nu$. For a complex block use a neighborhood where the phase has positive scalar product with the phase at the center.

On such a neighborhood $W_j=U_j/h_j$ is bounded in $H^1$ and $L^\infty$. The equations give
\[
 -\operatorname{div}(h_j^2\nabla W_j)
 =\epsilon_j(h_jF-U_j(F\cdot\nu)).
\]
The coefficients converge almost everywhere and are uniformly elliptic. It follows that $W=U/(U\cdot\nu)$ satisfies the limiting divergence equation. Testing the difference equation against a cutoff times $W_j-W$ gives strong local $H^1$ convergence. In this test the coefficient error tends to zero in $L^2$ after multiplication by $\nabla W$ by dominated convergence. The cutoff-cross terms tend to zero by strong $L^2$ convergence. Thus $\widehat U_j=W_j/|W_j|$ converges strongly in $H^1_{\rm loc}$, since $W_j\cdot\nu=1$.

Set $\rho_j=|U_j|\geq\eta$. Its equation is
\[
 -\Delta\rho_j+\rho_j|d\widehat U_j|^2
   =p_j\rho_j+\epsilon_j F\cdot\widehat U_j .
\]
Test with $\chi^2(\rho_j-1)$ for a compact cutoff. The potential term on the right equals
$-\epsilon_j^{-2}\chi^2\rho_j(1+\rho_j)(\rho_j-1)^2$. The term containing $|d\widehat U_j|^2$ tends to zero by strong convergence of these gradients and the bounded almost-everywhere convergence $\rho_j\to1$. The cutoff-cross term tends to zero by strong $L^2$ convergence of $\rho_j-1$. Therefore
\begin{equation}
 \int\chi^2|d\rho_j|^2+\epsilon_j^2\int\chi^2 p_j^2\longrightarrow0 .
 \label{eq:radialstrong}
\end{equation}
This proves strong local $H^1$ convergence of $U_j$.

For a smooth ambient test $\Phi$ on the same neighborhood, test \eqref{eq:euler} with $(U_j\cdot\Phi)U_j/\rho_j^2$. The test converges strongly in $H^1$ to $(U\cdot\Phi)U$. The resulting identity gives $\int p_j U_j\cdot\Phi\to\int |dU|^2U\cdot\Phi$, proving weak harmonicity there. Positive-coordinate regularity gives smoothness. Indeed, for $h=U\cdot\nu\geq\eta$, the equation $\operatorname{div}(h^2\nabla(U/h))=0$ gives H\"older regularity by the scalar De Giorgi--Nash theorem. Since $|U|=1$ and $h>0$, we have $h=1/|U/h|$, and Schauder theory and the harmonic equation give smoothness \cite{GT}. Cutoffs of squared gradient integral $O(\delta)$ across $\Sigma$ extend the weak harmonic equation to all of $\Sph^n$.

Finally, for a smooth equivariant tangent field $Z$ with support off $\Sigma$, let $Z_j=Z-(Z\cdot U_j)U_j/\rho_j^2$. It converges strongly in $H^1$ to $Z$ and is tangent to $U_j$. Testing \eqref{eq:euler} with $|Z_j|^2U_j/\rho_j^2$ gives
\[
 \int p_j|Z_j|^2\longrightarrow \int |dU|^2|Z|^2 .
\]
This uses the same local bounds and strong convergence as above. The quartic Hessian term $2\epsilon_j^{-2}(U_j\cdot Z_j)^2$ is zero. The second variations therefore converge on every finite-dimensional space of supported tangent fields, which passes the index bound to $U$.
\end{proof}

\begin{lemma}[Scalar form bounds and convergence of the energies]\label{lem:energy}
For a smooth equivariant first-block field $H$ supported off $\Sigma$,
\begin{equation}
 \int |dU|^2|H|^2\leq\int |dH|^2.
 \label{eq:scalarstable}
\end{equation}
Moreover $J_{\epsilon_j}(U_j)\to D(U)$.
\end{lemma}
\begin{proof}
Inequality \eqref{eq:scalarstable} follows from \eqref{eq:ground} and the local convergence of $p_j$ to $|dU|^2$ in distributions, obtained by testing with a scalar multiple of $U_j/\rho_j^2$. For the energy claim, take an invariant cutoff $\chi_\delta(R)$ equal to one for $R<\delta$ and zero for $R>2\delta$. Formula \eqref{eq:ground} gives
\[
 \int p_j\chi_\delta^2\leq\int|d(\chi_\delta V)|^2=O(\delta).
\]
Here the cutoff-gradient term and the term containing $e_*$ are both $O(\delta)$. The negative part of $p_j$ is $O(\epsilon_j)$, so the integral of its positive part in the tube is $O(\delta)+O(\epsilon_j)$. The local convergence of $p_j$ off $\Sigma$ now gives $\int p_j\to D(U)$. Also $\epsilon_j^2(p_j)_+\leq1$, so $\epsilon_j^2\int_{R<\delta}p_j^2\leq O(\delta)+O(\epsilon_j)$ for fixed $\delta$. Off the tube this penalty term tends to zero by \eqref{eq:radialstrong}. The tested energy identity in \eqref{eq:gap} then yields the claim.
\end{proof}

\section{Tangent profiles at the collapsed orbit}\label{sec:tangent}

We work in a tube about $\Sigma$. Let $y=(y_1,y_2,y_3)$ be stereographic normal coordinates with
\[
 (s,\operatorname{Re}z,\operatorname{Im}z)=\frac{2y}{1+|y|^2},
 \qquad q=\frac{1-|y|^2}{1+|y|^2},\qquad \lambda=\frac{2}{1+|y|^2}.
\]
The round metric is $\lambda^2 g_{\R^3}+q^2g_{\Sph^m}$. Write
$u(y)=(a,b e^{id\theta},c)\in\Sph^3$, so that $U=(a,b e^{id\theta},cY)$. Up to the volume of $\Sph^m$, the local energy is
\[
 \int w\big(|\nabla u|^2+P c^2\big)\dd y,\qquad
 w=\lambda q^m,\quad P=m\lambda^2/q^2 .
\]
Both coefficients are smooth near zero and $w>0$. The equation is
\begin{equation}
 -\Delta u=\nabla\log w\cdot\nabla u+
 (|\nabla u|^2+P c^2)u-Pc\,e_4 .
 \label{eq:normal}
\end{equation}
Here $e_4$ is the unit vector in the last coordinate of $\R\oplus\C\oplus\R$.

\begin{lemma}[Density and homogeneity]\label{lem:density}
The limit
\[
 \Theta=\lim_{\rho\downarrow0}\rho^{-1}\int_{B_\rho}(1+|\nabla u|^2)
\]
exists and is finite. Every sequence $u_j(y)=u(\rho_j y)$ with $\rho_j\downarrow0$ has a subsequence convergent weakly in $H^1$ on compact annuli to a homogeneous map of degree zero.
\end{lemma}
\begin{proof}
For the Euclidean stress tensor $T_{ij}=|\nabla u|^2\delta_{ij}-2\partial_i u\cdot\partial_j u$, equation \eqref{eq:normal} gives $|\operatorname{div} T|\leq C(1+|\nabla u|^2)$. The terms parallel to $u$ drop out. Integrating the divergence identity with the radial vector field $y$ gives, for $H(\rho)=\rho^{-1}\int_{B_\rho}(1+|\nabla u|^2)$,
\begin{equation}
 H'(\rho)\geq \frac{2}{\rho}\int_{\partial B_\rho}|\partial_\rho u|^2-CH(\rho).
 \label{eq:monotone}
\end{equation}
The inner boundary flux vanishes along a sequence since $\delta\int_{\partial B_\delta}|\nabla u|^2\to0$ along some sequence by finite energy. The same calculation gives the inequality centered at any point for balls contained in the smooth region, with a uniform constant on smaller tubes. From \eqref{eq:monotone}, $e^{C\rho}H(\rho)$ is nondecreasing and the integral of $\rho^{-1}\int_{\partial B_\rho}|\partial_\rho u|^2$ over $(0,\rho_0)$ is finite. The rescaled maps have uniformly bounded energies on compact sets. On compact annuli the integral of their squared radial derivatives tends to zero by the preceding integrability and scaling. Rellich compactness then gives the claimed homogeneity.
\end{proof}

\begin{lemma}[Strong convergence on annuli]\label{lem:annuli}
In Lemma~\ref{lem:density} one can take the convergence strong in $H^1_{\rm loc}(\R^3\setminus\{0\})$. The limiting map is weakly harmonic there.
\end{lemma}
\begin{proof}
Set $t=(y_2^2+y_3^2)^{1/2}$. For each fixed compact annulus the first-block form bound \eqref{eq:scalarstable}, in the rescaled coordinates, gives
\begin{align}
 \int |\nabla u_j|^2\phi^2&\leq C\int|\nabla\phi|^2,
       \label{eq:stablea}\\
 \int |\nabla u_j|^2\psi^2&\leq C\int\big(|\nabla\psi|^2+d^2t^{-2}\psi^2\big).
       \label{eq:stableb}
\end{align}
These integrals are Euclidean. The weights on both sides before comparison are $w(\rho_j y)$, uniformly comparable to one. We have omitted the nonnegative term $\rho_j^2P(\rho_j y)c_j^2$ on the left. In \eqref{eq:stablea}, $\phi$ is axisymmetric and odd, and in \eqref{eq:stableb}, $\psi$ is axisymmetric and even. For cutoff functions in one half-space with support away from $y_1=0$, use odd reflection in \eqref{eq:stablea}. For arbitrary axisymmetric cutoffs in \eqref{eq:stableb}, use the square root of the average of the square of the cutoff and of its reflection. Its gradient obeys the norm-chain inequality and the energy density is even.

On compact sets with $t$ bounded below, \eqref{eq:stableb} gives a two-dimensional estimate in $(y_1,t)$ with a bounded zeroth-order term. A radial logarithmic cutoff about a quotient point, equal to one on a disk of radius $\delta^2$ and zero outside radius $\delta$, gives
\begin{equation}
 \sup_j\int_{B_{\delta^2}^2}|\nabla u_j|^2\dd y_1\dd t
 \ \leq\ C\big(|\log\delta|^{-1}+\delta^2\big),
 \label{eq:quotient-small}
\end{equation}
uniformly for centers in any such compact set. The cylindrical measure is comparable to the planar measure on these disks.

For $E_j=1+|\nabla u_j|^2$, differentiating the rescaled equation \eqref{eq:normal} gives $-\Delta E_j\leq CE_j^2$. In fact the coefficients and their first derivatives are uniformly bounded on compact sets, the derivatives of the sphere-normal term are controlled after pairing with $\nabla u_j$, and products with second derivatives are absorbed by $|\nabla^2u_j|^2$. The inequality descends on $t>0$ to the quotient with the drift $t^{-1}\partial_t$. Estimate \eqref{eq:quotient-small} yields uniform local bounds on $E_j$ there. For details, if this failed, maximize $\operatorname{dist}(\cdot,\partial B)^2 E_j$ on a fixed quotient disk. At a maximizing point with value $M_j=E_j\to\infty$, rescale length by $M_j^{-1/2}$. On a unit disk in the rescaled variables, $E_j/M_j$ is bounded and equals one at the center. It satisfies a linear subsolution inequality with bounded drift and zeroth-order coefficient. The scalar mean-value inequality gives a positive lower bound for its integral on the unit disk. The original two-dimensional integral of $E_j$ over the corresponding disk has the same value, contrary to \eqref{eq:quotient-small}. The equation and elliptic estimates now give smooth convergence on compact subsets off the axis after passage to a subsequence.

Near the axis in a fixed annulus, $|y_1|$ is bounded below. Multiply a fixed cutoff in $y_1$ by the tube cutoff in $t$ which is one for $t<\delta^2$ and zero for $t>\delta$, linear in $\log t$ between these radii. The right side of \eqref{eq:stablea} is at most $C(|\log\delta|^{-1}+\delta^2)$ since the transverse measure is proportional to $t\dd t$. Using cutoffs in the two half-spaces gives
\[
 \sup_j\int_{\{t<\delta^2\}\cap K}|\nabla u_j|^2\dd y
 \leq C_K\big(|\log\delta|^{-1}+\delta^2\big)
\]
on each compact annulus $K$. This estimate and smooth convergence away from the axis give strong convergence of the gradients on all compact annuli. The rescaled drift and potential tend to zero there, so the weak equation passes to the limit by the strong convergence and uniform boundedness.
\end{proof}

\begin{proposition}[Classification of tangent profiles]\label{prop:class}
Every tangent profile is either $(0,0,1)$, $(0,0,-1)$, or the homogeneous extension of $(v_d,0)$.
\end{proposition}
\begin{proof}
The limiting map has the form $(A_0(\varphi),B_0(\varphi)e^{id\theta},C_0(\varphi))$ on $\Sph^2$. The real amplitude is odd across the equator, and the other amplitudes are even. Also $A_0\geq0$ in the northern hemisphere and $B_0\geq0$. By Lemma~\ref{lem:annuli} the map is harmonic and smooth away from the poles. In $x=\log\tan(\varphi/2)$ the equations become
\[
 \begin{gathered}
 -A_0''=\mathcal E A_0,\qquad -B_0''+d^2 B_0=\mathcal E B_0,\qquad
 -C_0''=\mathcal E C_0,\\
 \mathcal E=A_0'^2+B_0'^2+C_0'^2+d^2B_0^2 .
 \end{gathered}
\]
The first integrals $A_0C_0'-A_0'C_0$ and $A_0'^2+B_0'^2+C_0'^2-d^2B_0^2$ are constant, by the differential equations and the sphere constraint. Both constants vanish by finite cylindrical energy. If $A_0$ is nontrivial, the first integral and uniqueness for the common scalar equation imply $C_0=\mu A_0$. Parity gives $\mu=0$. At $x=0$, $A_0=0$, $B_0=1$, $B_0'=0$ and $A_0'=-d$ by the second first integral and the sign on $x<0$. Uniqueness yields \eqref{eq:rational}. If $A_0$ vanishes identically, then $B_0'=C_0'=0$ at zero by evenness. The second first integral gives $B_0=0$ there, and uniqueness gives $C_0\equiv\pm1$.
\end{proof}

\begin{theorem}[Removal of the collapsed orbit]\label{thm:remove}
The map $U$ in Lemma~\ref{lem:local} is smooth on $\Sph^n$.
\end{theorem}
\begin{proof}
Suppose a sequence of dilations tends to $(v_d,0)$ on annuli. In the normal coordinates use the tangent fields $Z_j=\eta(|y|)(e_4-c_j u_j)$ with a fixed smooth annular test $\eta$. Upon returning to the original map the last component of the field carries the factor $Y$. These are smooth equivariant fields supported off $\Sigma$. By Lemma~\ref{lem:annuli} the rescaled second variations converge, after dividing by the positive scaling factor and normalizing angular volumes, to
\[
 \int_0^\infty\big(\rho^2\eta'^2-2d\eta^2\big)\dd\rho .
\]
Indeed, the fields converge strongly in $H^1$ on their support, are uniformly bounded, and the scaled potential corresponding to the $\Sph^m$ derivatives carries a factor $\rho_j^2$. Choose $\eta$ to make this integral negative as in Lemma~\ref{lem:hardy}. A subsequence of the original annular supports is disjoint, giving infinitely many negative directions for $U$. This contradicts Lemma~\ref{lem:local}. All tangent profiles are therefore constant. Since $\rho^{-1}\int_{B_{2\rho}\setminus B_\rho}|\nabla u|^2\to\Theta$ by Lemma~\ref{lem:density}, strong convergence on annuli gives $\Theta=0$.

We verify that vanishing density gives uniform small oscillation. For $|y|\simeq\rho$ and $0<r\leq \rho/8$, apply the centered form of \eqref{eq:monotone} on balls avoiding zero. Comparison with the radius $\rho/8$ gives
\[
 \sup_{\substack{\rho\leq |y|\leq2\rho\\0<r\leq\rho/8}}
 r^{-1}\int_{B_r(y)}(1+|\nabla u|^2)\leq C H(4\rho)\longrightarrow0 .
\]
The same estimate holds on slightly larger annuli. If $\rho^2\sup_{\rho\leq|y|\leq2\rho}|\nabla u|^2$ failed to tend to zero, take an annular ball of radius comparable to $\rho$ around a point of large scaled gradient. The point selection using distance squared times $E=1+|\nabla u|^2$ gives a point with $E=M$ and a ball of radius $h/\sqrt M$ on which $E/M$ is bounded, for some fixed $h>0$ along the chosen sequence. Take $h$ small enough that this ball falls within the range of the centered estimate. The Bochner inequality and the mean-value inequality in the rescaled three-dimensional coordinates then give a positive lower bound for $(h/\sqrt M)^{-1}\int E$ on this ball. This contradicts the centered estimate.

It follows that the oscillation on shrinking annuli tends to zero. The oddness forces $a=0$ on the equatorial plane, and equivariance forces $b=0$ on the complex axis. Thus $a,b\to0$ uniformly, and $c\to\sigma$ for a single sign $\sigma\in\{-1,1\}$, by connectedness of a punctured normal ball and $a^2+b^2+c^2=1$. At each point of $\Sigma$, take the fixed unit target vector in the $\sigma Y$ direction. Its scalar product with $U$ is bounded below by a positive number in some neighborhood. Positive-coordinate regularity as in Lemma~\ref{lem:local} applies to the weak equation across $\Sigma$ and gives smoothness.
\end{proof}

\section{Degree and completion of the proofs}\label{sec:degree}

At the collapsed orbit $U(0,0,X)=(0,0,\sigma X)$. Compare $U$ with
\[
 G_\sigma(s,z,X)=\frac{(s,z^d,\sigma X)}{\big(s^2+|z|^{2d}+|X|^2\big)^{1/2}}.
\]
Their straight-line interpolation in the ambient space never vanishes. For $s\ne0$ their real components have the same strict sign. For $z\ne0$ their complex components have the same phase and positive magnitudes. On the remaining orbit the maps agree. Normalizing the interpolation gives a homotopy. The local Brouwer degree of the polynomial map $(s,z,X)\mapsto(s,z^d,\sigma X)$ at its only zero is $\sigma^{m+1}d$, by the product formula for local degrees. This equals the sphere degree of $G_\sigma$ and hence of $U$.

For any $0<\delta<\delta_0$, choose $k$ as in Corollary~\ref{cor:persistence}. Lemma~\ref{lem:energy} and Theorem~\ref{thm:remove} give a smooth harmonic map with energy in $[D_*-\delta,D_*-\gamma_k]$. A target reflection adjusts the sign of its degree if needed. Choosing $\delta\downarrow0$ proves Theorem B and proves Theorem A for $n\geq4$ and nonzero degrees. Constants give degree zero and the classical constructions \cite{SmithThesis,Smith} cover $n\leq3$.

\begin{remark}[A nodal last component]
If $c$ has one sign, then it is nowhere zero on $q>0$ by Theorem~\ref{thm:remove} and the strong maximum principle, since $|c|=1$ on $\Sigma$. The ground-state identity in the last block gives $D(U)\leq m\int q^{-2}$ by taking scalar test functions approaching one when $m>1$. Here the cutoff at $q=0$ has vanishing gradient cost because the normal dimension is $m+1>2$. For $m=30$, $d=17$ this bound, divided by $\vol(\Sph^{33})$, is $960/29$. The maps with energy close to $D_*/\vol(\Sph^{33})=1088$ therefore have a sign-changing last amplitude.
\end{remark}


\begin{thebibliography}{XXXXX}

  
\bibitem[EL83]{EL83}
J. Eells and L. Lemaire, \emph{Selected topics in harmonic maps}, C.B.M.S.50 A.M.S.,1983.


\bibitem[ER93]{ER}
J. Eells and A. Ratto, \emph{Harmonic Maps and Minimal Immersions with Symmetries}, Annals of Mathematics Studies, vol. 130, Princeton University Press, Princeton, NJ, 1993.

\bibitem[Ga02]{Gastel}
A. Gastel, \emph{Torus equivariant harmonic maps between spheres}, Topology \textbf{41} (2002), 213--227.

\bibitem[GT01]{GT}
D. Gilbarg and N. S. Trudinger, \emph{Elliptic Partial Differential Equations of Second Order}, Classics in Mathematics, Springer-Verlag, Berlin, 2001.

\bibitem[Mi22]{Michelat}
A. Michelat, \emph{On the Morse index of critical points in the viscosity method}, Calc. Var. Partial Differential Equations \textbf{61} (2022), Paper No.~42.

\bibitem[PS19]{PS}
T. P\"uttmann and A. Siffert, \emph{Harmonic self-maps of cohomogeneity one manifolds}, Math. Ann. \textbf{375} (2019), 247--282.

\bibitem[Sm72]{SmithThesis}
R. T. Smith, \emph{Harmonic Mapping of Spheres}, Ph.D. thesis, University of Warwick, 1972.

\bibitem[Sm75]{Smith}
R. T. Smith, \emph{Harmonic mappings of spheres}, Amer. J. Math. \textbf{97} (1975), 364--395.

\bibitem[Y82]{Y82}
S.T.Yau, \emph{Seminar on differential geometry}, Ann. Math.Study 102 Princeton Univ. Press, 1982.

\end{thebibliography}
\end{document}